\documentclass[12pt, reqno]{amsart}

\usepackage{amsmath, amssymb, amsthm, amsfonts, mathtools, array, xfrac, float, multirow, indentfirst, url, enumerate, comment, fullpage, afterpage, pifont, makecell}

\mathtoolsset{showonlyrefs}

\usepackage{xcolor}
\usepackage{xurl}
\usepackage{hyperref}
\usepackage{diagbox}
\usepackage{booktabs, siunitx, xcolor, graphicx}
\usepackage{amsmath}
\usepackage{array}
\newcolumntype{?}{!{\vrule width 1pt}}
\usepackage{appendix}
\usepackage{tikz}
\usepackage[outline]{contour} % glow around text
\usetikzlibrary{decorations.markings}

\tikzset{>=latex} % for LaTeX arrow head
\colorlet{myblue}{blue!80!black}

\allowdisplaybreaks

\theoremstyle{plain}
\newtheorem{theorem}{Theorem}[section]
\newtheorem{corollary}[theorem]{Corollary}
\newtheorem{lemma}[theorem]{Lemma}

\newtheorem{proposition}[theorem]{Proposition}

\theoremstyle{definition}
\newtheorem*{remark}{Remark}

\newcommand{\Mod}[1]{\ (\mathrm{mod}\ #1)}
\newcommand{\Cart}{C_{\mathrm{Artin}}}
\DeclareMathOperator{\lcm}{lcm}

\title[On the sum of a prime and a square-free with conditions]{On the sum of a prime and a square-free number coprime to integers with at most five prime factors}

\author[W.~Hoare]{Wilkie Hoare}
\address{WH: School of Mathematics, University of Bristol, Fry Building, Woodland Road, Bristol, BS8 1UG, United Kingdom}
\email{ii22500@alumni.bristol.ac.uk}

\author[E.~S.~Lee]{Ethan~Simpson~Lee}
\address{ESL: University of the West of England, School of Computing and Creative Technologies, Coldharbour Lane, Bristol, BS16 1QY} 
\email{ethan.lee@uwe.ac.uk}
\urladdr{\url{https://sites.google.com/view/ethansleemath/home}}

\author[A.~Pearce-Crump]{Andrew Pearce-Crump}
\address{APC: School of Mathematics, University of Bristol, Fry Building, Woodland Road, Bristol, BS8 1UG, United Kingdom}
\email{andrew.pearce-crump@bristol.ac.uk}
\urladdr{\url{https://www.andrewpearcecrump.com/}}

\begin{document}

\begin{abstract}
Representing an integer as a prime plus a square-free number is a provable relaxation of Goldbach's conjecture which can be sharpened by requiring the square-free summand to be coprime to a fixed integer $k$. We prove, for any odd $k > 1$ with at most five prime factors, that every $n\geq 108$ is a sum of a prime and a square-free number coprime to $k$. We also prove the corresponding result for every even integer $n \geq 108$ when $k > 1$ is even and has at most five prime factors. 
\end{abstract}

\maketitle

%==============================================================================
\section{Introduction}\label{sec:intro}
%==============================================================================

%\purple{This draft is under construction and is incomplete, only some priority aspects have been completely addressed; the rest is likely to contain small (insignificant) typos or is waiting to be updated.}

In 1742, Goldbach conjectured that every even integer greater than $2$ is a sum of two primes. The conjecture remains open, though it has been verified computationally up to $4\cdot10^{18}$ \cite{oliveira2014empirical}. Its difficulty has long motivated the study of additive problems in which one of the two primes is replaced by a member of a more abundant set. 

A natural relaxation replaces one prime by a square-free number. Since the square-free numbers have density $6/\pi^2$, they are considerably more abundant than the primes, which allows one to establish complete results that are currently out of reach in the prime setting. In particular, Estermann \cite{estermann1931representations} proved every sufficiently large integer $n$ can be written as the sum of a prime and a square-free number, with the number $T(n)$ of such representations satisfying
\[
   T(n)\sim\Cart\,\frac{n}{\log n}\prod_{p\mid n}\left(1+\frac{1}{p^2-p-1}\right),
\]
where
\[
   \Cart=\prod_{p}\left(1-\frac{1}{p(p-1)}\right)=0.3739558\ldots
\]
is Artin's constant \cite{Moree, wrench1961evaluation}. Dudek \cite{dudek2017sum} proved that every integer $n > 2$ is the sum of a prime and a square-free number, which completes Estermann's result.

In this paper, we study a related problem that lies closer to the Goldbach conjecture. Namely, for a fixed integer $k > 1$, we seek representations $n=p+s_k$ in which $p < n$ is prime and $s_k$ is square-free and coprime to $k$. Note that we can restrict our attention to square-free $k$ without loss of generality. Furthermore, writing $\omega(k)$ for the number of distinct prime factors of $k$, one naturally expects complete results to become harder to prove as $\omega(k)$ increases.

In a sequence of earlier works \cite{francis2022additive, hathi2024sum, lee2025sum}, the problem has been settled for $k$ with $\omega(k) \leq 2$. Specifically, Francis and the second author \cite{francis2022additive} were the first to establish complete results with $k < 10^5$ and $\omega(k) = 1$, Hathi and Johnston \cite{hathi2024sum} extended their framework to cover general $k < 10^5$, and the second author and O'Clarey \cite{lee2025sum} removed the $10^5$ barrier for every $k$ with $\omega(k) \leq 2$ using elementary methods. 
In the following result, we extend these results to settle the problem for $k$ with $\omega(k) \leq 5$. 

\begin{theorem}\label{thm:main}
Fix any integer $k>1$ with at most five distinct prime factors.
\begin{enumerate}
    \item If $k$ is odd, every $n\geq 108$ is a sum of a prime and a square-free number coprime to $k$.
    \item If $k$ is even, the same holds for every even $n\geq 108$.
\end{enumerate}
\end{theorem}

The remainder of this paper is devoted to the proof of Theorem \ref{thm:main}. To this end, we introduce the necessary notation, collect auxiliary results, and compute explicit bounds for weighted counting functions of central importance ($R_k(n)$ and $B_q(n)$) in Section \ref{sec:notation}, before proving Theorem \ref{thm:main} in Section \ref{sec:main_proof}. Our approach follows the general framework of \cite{francis2022additive,hathi2024sum,LeeOClarey,lee2025sum}, but incorporates several refinements that allow the method to be pushed further. Three features of the present argument are particularly important:
\begin{enumerate}[(i)]
    \item We establish sharper explicit lower bounds for $R_k(n)$, the weighted number of representations $n=p+s_k$ where $p<n$ is prime and $s_k$ is square-free with $(s_k,k)=1$, in Proposition \ref{prop:estimate}. This counting function is central to the arguments of both this paper and earlier works. The main refinement occurs in the Brun--Titchmarsh range, where we retain the condition $(n-p,k)=1$ and invoke a new residue-class argument to reduce the size of the resulting error term.
    \item We establish complementary explicit bounds for $B_q(n)$ in Proposition \ref{prop:estimate_Bq}, which measures the contribution from representations for which $q\mid n-p$ and hence the loss incurred by additionally requiring $(n-p,q)=1$. Together with Proposition \ref{prop:estimate}, these bounds allow us to handle the critical cases where $k$ has prime factors in $\{3,5,7\}$.
    \item A computational verification reaching $n\leq2\cdot10^{12}$ is given in Lemma \ref{lem:computations}. For comparison, earlier works have only verified their intended results up to $n < 10^{10}$. While the extent of our extra computations is somewhat arbitrary, it allows for additional flexibility in the subsequent analytic arguments.
    %All scripts, data and certificates are available in the accompanying repository \cite{hoare2026code}.
\end{enumerate}
Each proof of Propositions \ref{prop:estimate} and \ref{prop:estimate_Bq} is rather lengthy and would disrupt the argument. Therefore, we defer their proofs to Sections \ref{sec:Rk_proof} and \ref{sec:proof_Bq}, respectively. Similarly, full details of our computations to verify Lemma \ref{lem:computations} are given in Section \ref{sec:computations}. 

\begin{remark}
The threshold $108$ in Theorem \ref{thm:main} cannot be lowered. For example, $n=107$ admits no representation coprime to $k=3\cdot5\cdot17\cdot23\cdot47=275655$. However, lower thresholds are admissible when $\omega(k) \leq k_0$. Specifically, the threshold can be lowered to $36$ when $\omega(k)\leq 2$ \cite{lee2025sum}, $60$ when $\omega(k)\leq 3$, and $84$ at $\omega(k)\leq 4$. %For interest, the threshold is $168$ when $\omega(k)\leq 6$.
\end{remark}

\begin{remark}
A related line of research stems from a result by Chen \cite{chen2002representation}, who proved that every sufficiently large even integer can be written as the sum of a prime and a semi-prime (i.e., an integer with at most two prime factors). Explicit progress towards this problem has been made by Bordignon, Johnston, and Starichkova \cite{BJS,BS}. In contrast to the square-free setting, however, proving a complete result appears to be substantially more difficult. Nevertheless, inspired by a classical theorem of R\'{e}nyi \cite{Renyi}, Johnston and Starichkova \cite{JS} proved that every even integer $n \geq 4$ can be written as the sum of a prime and an integer with at most $395$ prime factors, a bound that improves to $31$ under the Generalised Riemann Hypothesis.
\end{remark}

\section{Notation and auxiliary results}\label{sec:notation}

\subsection{Notation}

We write $p$ and $q$ for primes, $\mu$ for the M\"obius function, $\varphi$ for Euler's totient function, and $\omega(k)$ for the number of distinct prime factors of $k$. A positive integer $m$ is {square-free} if $p \mid m$ does not imply $p^2 \mid m$, or equivalently if $\mu^2(m)=1$. We also define the prime-counting functions
\begin{equation*}
   \theta(x)=\sum_{p\leq x}\log p, \quad
   \theta(x;q,a)=\sum_{\substack{p\leq x\\ p\equiv a\Mod{q}}}\log p, \quad\text{and}\quad
   \pi(x;q,a)=\sum_{\substack{p\leq x\\ p\equiv a\Mod{q}}} 1 .
\end{equation*}
Explicit bounds for each of these counting functions are provided in Section \ref{ssec:pnt_errors}. 
Finally, we define two counting functions of central importance in this paper:
\begin{equation*}
    R_k(n) = \sum_{\substack{p < n \\ (n-p,k) = 1}} \mu^2(n-p) \log{p} 
    \quad\text{and}\quad 
    B_q(n) = \sum_{\substack{p < n \\ q \mid n-p}} \mu^2(n-p) \log{p} .
\end{equation*}

\subsection{The error in the prime number theorem}\label{ssec:pnt_errors}

Next, we recall the following bounds for the error term in the prime number theorem and prime number theorem for arithmetic progressions, which will be useful throughout.

\begin{theorem}[\text{Broadbent \textit{et al.} \cite{broadbent2021sharper}}]\label{thm:lethbridge_thm}
For $n > e^{20} \approx 4.8517\cdot 10^8$, we have
\begin{equation}\label{eqn:lethbridge_k}
      \lvert \theta(n) - n \rvert \leq 0. 375 \frac{n}{(\log{n})^3}.
 \end{equation}
\end{theorem}

\begin{theorem}[\text{Bennett \textit{et al.} \cite{bennett2018explicit}}]\label{thm:BennettEtAl}
Let $q\geq 3$ be an integer and $a$ be an integer that is co-prime to $q$. There exist explicit constants $c_{\theta}(q)$ and $x_{\theta}(q)$ such that
\begin{equation*}
    \left| \theta(n;q,a) - \frac{n}{\varphi(q)} \right| < c_{\theta}(q)\frac{n}{\log{n}}
\end{equation*}
for all $n\geq x_{\theta}(q)$. Explicit values for these constants are tabulated in \cite{bennett2018explicit}. Here, $c_\theta(q)\leq c_0(q)$ and $x_\theta(q)\leq x_0(q)$ with
\begin{equation*}
    c_0(q) =
    \begin{cases}
        \frac{1}{840} & \text{if } 3\leq q\leq 10^4 , \\
        \frac{1}{160} & \text{if } q > 10^4 ,
    \end{cases}
    \quad\text{and}\quad
    x_0(q)=
    \begin{cases}
        8\cdot10^9 & \text{if } 3\leq q\leq 10^5 , \\
        e^{0.03\sqrt{q}(\log{q})^3} & \text{if } q > 10^5 .
    \end{cases}
\end{equation*}
\end{theorem}

We also require Montgomery and Vaughan's version of the Brun--Titchmarsh theorem, proved in \cite{montgomery1973large}, which tells us that for any $x>q$ and $(a,q)=1$, we have
\begin{equation}\label{eqn:BrunTitchmarsh}
    \pi(x;q,a) \leq \frac{2 x}{\varphi(q) \log(x/q)} .
\end{equation}

\subsection{Explicit bounds for $R_k(n)$}\label{ssec:Rm_proof}

For fixed odd and square-free choices of $k$, explicit lower bounds for $R_k(n)$ that hold for all $n \geq 2\cdot 10^{12}$ satisfying $(n,k) = 1$ are an important ingredient in our upcoming proof of Theorem \ref{thm:main}. Therefore, we prove the lower bounds in the following result. 

\begin{theorem}\label{thm:Rm_bounds_new}
For every $n \geq 2\cdot 10^{12}$ such that $(n,k) = 1$, we have $R_k(n) > \alpha_k n$, where the following pairs $(k,\alpha_k)$ are admissible:
\begin{equation} 
\begin{tabular}{c|cccccccc}
    $k$ & $1$ & $3$ & $5$ & $7$ & $15$ & $21$ & $35$ & $105$ \\
    \hline
    $\alpha_k$ & $0.336775$ & $0.200473$ & $0.262482$ & $0.279591$ & $0.15678$ & $0.166938$ & $0.203566$ & $0.120652$ \\
\end{tabular} 
\end{equation}
\end{theorem}

To prove Theorem \ref{thm:Rm_bounds_new}, we first prove Lemma \ref{lem:expansion} below, which provides an equivalent definition for $R_k(n)$. Using this definition, we prove Proposition \ref{prop:estimate}, and then apply this result (in conjunction with the results in Section \ref{ssec:pnt_errors}) to prove the desired lower bounds.

\begin{lemma}\label{lem:expansion}
For $k$ odd and square-free with $(n,k)=1$, we have
\begin{equation}\label{eq:expansion}
    R_k(n) = \sum_{\substack{d\leq\sqrt n\\(d,k)=1}}\mu(d)\sum_{e\mid k} \mu(e) \theta(n;ed^2,n) - \mathbf{1}_{k = 1} \mathbf{1}_{n\text{ prime}} \log{n} \sum_{d \leq \sqrt{n}} \mu(d) ,
\end{equation}
where $\mathbf{1}_{k = 1} = 1$ if $k = 1$, $\mathbf{1}_{k = 1} = 0$ otherwise, and $\mathbf{1}_{n\text{ prime}} = 1$ if $n$ is prime, $\mathbf{1}_{n\text{ prime}} = 0$ otherwise.
\end{lemma}

\begin{proof}
Note that
\begin{equation}\label{eqn:handy_identities}
    \mu^2(n-p)=\sum_{d^2\mid(n-p)}\mu(d)
    \quad\text{and}\quad
    \sum_{\substack{e\mid k\\ e\mid(n-p)}}\mu(e)=\sum_{e\mid (n-p,k)}\mu(e)
    =
    \begin{cases}
        1 &\text{if $(n-p,k)=1$},\\ 
        0 &\text{otherwise.}
    \end{cases}
\end{equation}
From these observations, for $k$ odd and square-free with $(n,k)=1$, we can write
\begin{align*}
    R_k(n)
    &= \sum_{p < n} \mu^2(n-p) \log{p} \sum_{e\mid (n-p,k)} \mu(e) \\ 
    &= \sum_{p<n} \log{p} \sum_{d^2\mid n-p} \mu(d) \sum_{e\mid (n-p,k)} \mu(e) \\
    %&= \sum_{e\mid k} \mu(e) \sum_{p<n} \log{p} \sum_{ed^2\mid n-p} \mu(d) \\
    %&= \sum_{e\mid k} \mu(e) \sum_{d \leq \sqrt{n}} \mu(d) \theta(n;ed^2,n) \\
    &= \sum_{d \leq \sqrt{n}} \mu(d) \sum_{e\mid k} \mu(e) \sum_{\substack{p<n \\ p\equiv n\Mod{\lcm(e,d^2)}}}\log p \\
    &= \sum_{d \leq \sqrt{n}} \mu(d) \sum_{e\mid k} \mu(e) \theta(n;\lcm(e,d^2),n) 
    - \mathbf{1}_{n\text{ prime}} \log{n} \sum_{d \leq \sqrt{n}} \mu(d) \sum_{e\mid k} \mu(e) \\
    &= \sum_{d \leq \sqrt{n}} \mu(d) \sum_{e\mid k} \mu(e) \theta(n;\lcm(e,d^2),n) 
    - \mathbf{1}_{k = 1} \mathbf{1}_{n\text{ prime}} \log{n} \sum_{d \leq \sqrt{n}} \mu(d) .
\end{align*}
%Terms with $(d,k)>1$ contribute nothing:
If $q \mid (d,k)$ and $(d,k)>1$ in the first sum, then $q \mid d^2$. Thus, for every $e' \mid k/q$, the divisors $e'$ and $qe'$ give the same modulus $\lcm(e',d^2)=\lcm(qe',d^2)$ and cancel pairwise, since they occur with opposite signs. It follows that only summands satisfying $(d,k) = 1$ contribute, and for these $\lcm(e,d^2) = ed^2$. The result follows naturally.
\end{proof}

\begin{proposition}\label{prop:estimate}
Suppose that $n_0 \geq 8\cdot 10^9$, $k$ is odd and square-free, $A\in(0,1/2)$, $1\leq c^2 \leq 10^5/k$, $k Z^2 \leq n_0$, and $Z > c$. Let 
\begin{equation*}
    E(m,n) :=
    \begin{cases}
        \frac{0.375}{(\log{n})^2} &\text{if $m = 1$,}\\
        c_{\theta}(m) &\text{if $m > 1$,}
    \end{cases}
\end{equation*}
in which $c_{\theta}(m)$ are the constants in Theorem \ref{thm:BennettEtAl}. We also let
\begin{align*}
    \Sigma_1(c,k) = \sum_{\substack{d\leq c\\(d,k)=1}} \mu^2(d) \sum_{e\mid k} E(ed^2,n) , \quad
    \Sigma_2(c,Z,k) &= \sum_{\substack{c < d \leq Z \\(d,k)=1}} \frac{\mu^2(d)}{\varphi(d^2)} + \frac{4}{Z} , \quad\text{and} \\
    \Sigma_3(c,Z,k) &= \sum_{\substack{c < d \leq Z \\(d,k)=1}} \frac{\mu^2(d)}{\varphi(d^2)} \left(1 - \frac{\log{(kd^2)}}{\log{n}}\right)^{-1} .
\end{align*}
For every $n\geq n_0$ with $(n,k)=1$, we have
\begin{align*}
    \Bigg| \frac{R_k(n)}{n} - \prod_{q\mid k} \frac{q-2}{q-1} \prod_{p\nmid kn} \frac{p^2 - p -1}{p^2-p} \Bigg|
    &\leq \mathfrak{E}_1(k,n,c,A,Z) ,
\end{align*}
where
\begin{align*}
    \mathfrak{E}_1(k,n,c,A,Z) &= \frac{\Sigma_1(c,k)}{\log{n}} + \frac{n^{A-1} \log{k}}{\sqrt{k}}\\
    &\qquad + \Bigg( \Sigma_2(c,Z,k) + 2 \Sigma_3(c,Z,k) + \frac{8}{Z(1-2A)} \Bigg) \prod_{q\mid k} \frac{q-2}{q-1} \\
    &\qquad + \Bigg(\frac{2^{\omega(k)} n^{A-1}}{\sqrt{k}} 
    + \left(\frac{n^A}{\sqrt{k}}-1\right)^{-1} \prod_{q\mid k} \left(\frac{q+1}{q}\right) \\
    &\qquad+ \frac{2^{\omega(k)} + \mathbf{1}_{k = 1}}{\sqrt{n}} \Bigg) \log{n} .
\end{align*}
\end{proposition}

\begin{proof}
To streamline the exposition, we defer the details of this proof to Section \ref{sec:Rk_proof}.
\end{proof}

\begin{proof}[Proof of Theorem \ref{thm:Rm_bounds_new}]
Fix $n_0 = 2\cdot 10^{12}$. Let $k$ be odd and square-free, $A\in(0,1/2)$ such that the conditions in Proposition \ref{prop:estimate} hold, $c = \lfloor 10^{5/2} / \sqrt{k} \rfloor$, and $Z = 10^5$. It follows from standard arguments that
\begin{align*}
    \prod_{q\mid k} \frac{q-2}{q-1} \prod_{p \nmid kn} \frac{p^2 - p -1}{p^2-p} 
    > \Cart \prod_{q\mid k} \frac{q^2 - 2q}{q^2 - q -1} .
\end{align*}
Therefore, for every $n\geq n_0$ with $(n,k)=1$, by Proposition \ref{prop:estimate} we have
\begin{equation}\label{eqn:fork}
    \frac{R_k(n)}{n} 
    > \Cart \prod_{q\mid k} \frac{q^2 - 2q}{q^2 - q -1} 
    - \mathfrak{E}_1(k,n,c,A,Z) .
\end{equation}
Therefore, all that remains is to choose $A$ that maximises the right-hand side of \eqref{eqn:fork}, which is increasing in $n$ throughout the range under consideration. For each fixed choice of $k$, we systematically determine the optimal choice of $A$ to six decimal places; our choices and the resultant computations we obtain are presented in Table \ref{tab:detailed_comps}. 
%The upper bound for $R(n)$ is proved following similar arguments, taking an upper bound from Proposition \ref{prop:estimate}. 
\end{proof}

\begin{table}[]
    \centering
    \begin{tabular}{|c|c|c|c|c|c|}
        \hline
        $k$ & $A$ & $\Sigma_1$ & $\Sigma_2$ & $\Sigma_3$ & $R_k(n)/n$ \\
        \hline
        $1$ & $0.417301$ & $0.59123$ & $0.00322$ & $0.00619$ & $0.336775$ \\
        $3$ & $0.443722$ & $0.40654$ & $0.00367$ & $0.0071$ & $0.200473$ \\
        $5$ & $0.439804$ & $0.32124$ & $0.00561$ & $0.01092$ & $0.262482$ \\
        $7$ & $0.440077$ & $0.27167$ & $0.00714$ & $0.01392$ & $0.279591$ \\
        $15$ & $0.461668$ & $0.20577$ & $0.00669$ & $0.013$ & $0.15678$ \\
        $21$ & $0.461901$ & $0.1867$ & $0.00836$ & $0.01632$ & $0.166938$ \\
        $35$ & $0.458742$ & $0.15419$ & $0.01368$ & $0.02661$ & $0.203566$ \\
        $105$ & $0.475597$ & $0.10578$ & $0.0167$ & $0.0323$ & $0.120652$ \\
        \hline
    \end{tabular}
    \caption{Optimised choices for $A$ for each $k$, with corresponding upper bound computations for $\Sigma_1$, $\Sigma_2$, $\Sigma_3$ as defined in Proposition \ref{prop:estimate}, and corresponding lower bound computations for $R_k(n)/n$.}
    \label{tab:detailed_comps}
\end{table}

\subsection{Explicit bounds for $B_q(n)$}\label{ssec:Bq_proof}

For fixed primes $q \geq 3$, we also require explicit upper bounds for $B_q(n)$ that hold for all $n \geq 2\cdot 10^{12}$ satisfying $(n,q) = 1$. These facilitate important intermediate arguments in our upcoming proof of Theorem \ref{thm:main}. We first prove the following result, which provides convenient upper bounds for our application.
%The following result establishes explicit upper bounds for the inner sum in the lower bound of Lemma \ref{lem:m_inequlaity}. 

\begin{lemma}\label{lem:upper_bounds}
If $n \geq 8\cdot 10^9$ and $(n,q) = 1$, then
\begin{equation*}
    \frac{B_q(n)}{n}  
    \leq 
    \begin{cases}
        \frac{1}{q} + \frac{1}{420\log{n}} &\text{if $q \leq 100$,} \\
        \frac{1}{q-1} + \frac{1}{160\log{n}} &\text{if $100 < q \leq 10^5$,} \\
        \max\left\{ \frac{4}{10^5-1}, \left(1 + \frac{1}{\sqrt{n}}\right) \frac{\log{n}}{\sqrt{n}} \right\} &\text{if $q > 10^5$.} 
    \end{cases}
\end{equation*}
Additionally, if $n \geq 2\cdot 10^{12}$, then the upper bound for $q > 10^5$ is bounded from above by $0.000041$. 
\end{lemma}

\begin{proof}
By definition, we have
\begin{equation*}
    B_q(n)
    \leq \theta(n;q,n) - \theta(n;q^2,n)
    = \sum_{j=1}^{q-1} \theta(n;q^2,n + jq) .
\end{equation*}
If $q \leq 100$, then it follows from Theorem \ref{thm:BennettEtAl} that
\begin{equation*}
    \frac{B_q(n)}{n} 
    \leq \frac{\theta(n;q,n) - \theta(n;q^2,n)}{n} 
    \leq \frac{1}{q} + \frac{1}{420\log{n}} 
\end{equation*}
If $100 < q \leq 10^5$, then it also follows from Theorem \ref{thm:BennettEtAl} that
\begin{equation*}
    \frac{B_q(n)}{n} 
    \leq \frac{\theta(n;q,n)}{n} 
    \leq \frac{1}{q-1} + \frac{1}{160\log{n}} .
\end{equation*}
Next, we recall a trivial bound, which states there are at most $\lceil n/q \rceil$ primes less than $n$ that are congruent to $n\Mod{q}$. So, if $q > 10^5$, then \eqref{eqn:BrunTitchmarsh} and the trivial bound also tell us that 
\begin{align*}
    \frac{B_q(n)}{n} 
    \leq \frac{\pi(n;q,n) \log{n}}{n}  
    &\leq
    \begin{cases}
        \frac{2}{q - 1} \left(1 - \frac{\log{q}}{\log{n}}\right)^{-1} \leq \frac{4}{q - 1} &\text{if $10^5 < q \leq \sqrt{n}$,} \\
        \left(\frac{1}{q} + \frac{1}{n}\right) \log{n} \leq \left(1 + \frac{1}{\sqrt{n}}\right) \frac{\log{n}}{\sqrt{n}} &\text{if $q > \sqrt{n}$.}
    \end{cases}
\end{align*}
%To prove the remaining cases $q \in \{3,5,7\}$, note by Theorems \ref{thm:lethbridge_thm} and \ref{thm:Rm_bounds_new} that
%\begin{equation*}
%    B_q(n)
%    \leq R(n) - R_q(n)
%    < \theta(n) - \alpha_q n
%    \leq \left( 1 - \alpha_q + \frac{0.375}{(\log{n})^2} \right) n .
%\end{equation*}
Combining observations, we have proved each upper bound in the stated result. 
\end{proof}

The bounds in Lemma \ref{lem:upper_bounds} suffice for most $k$, but they cannot be applied to cover $k$ with small prime divisors. To handle these remaining cases, we require the following result, which appears technical but allows us to treat these exceptional small cases and thereby obtain a complete result.

\begin{proposition}\label{prop:estimate_Bq}
Suppose $n \geq n_0 \geq 8\cdot 10^9$, $q$ is an odd prime such that $(n,q) = 1$, and $A\in (0,1/2)$. 
For $i\in\{1,2\}$, let $Z_i, c_i \geq 1$ be integers satisfying $q^i c_i^2 \leq 10^5$, $Z_i > c_i$, and $q Z_i \leq n_0^{A}$.   
For every $n\geq n_0$ with $(n,q)=1$, we have
\begin{align*}
    \Bigg| \frac{B_q(n)}{n} - \frac{1}{q} \prod_{p\nmid q n} \left( 1 - \frac{1}{p(p-1)} \right) \Bigg|
    &\leq \sum_{i=1}^{2} \mathcal{E}_i(n,c_i,Z_i,q) 
    + \left( q n^{-2A} + n^{-A} + \frac{n^{A-1}}{q} \right) \log{n} ,
\end{align*}
in which
\begin{equation}\label{eqn:curlyE_def}
\begin{split}
    \mathcal{E}_i(n,c_i,Z_i,q) 
    &= \frac{1}{\log{n}} \sum_{\substack{d\leq c_i\\(d,q)=1}} \mu^2(d) E(q^id^2,n) \\
    &\qquad+ \frac{2}{\varphi(q^i)} \Bigg( \frac{\Sigma_2(c_i,Z_i,q)}{2} + \Sigma_3(c_i,Z_i,q^i) + \frac{4}{Z_i (1-2A)} \Bigg) .
\end{split}
\end{equation} 
\end{proposition}

\begin{proof}
To streamline the exposition, we defer the details of this proof to Section \ref{sec:proof_Bq}.
\end{proof}

\section{Proof of Theorem \ref{thm:main}}\label{sec:main_proof}

Fix a positive integer $k > 1$ and note that we can restrict our attention to square-free $k$ without loss of generality. By the following lemma, it further suffices to prove Theorem \ref{thm:main} for odd square-free choices of $k$.

\begin{lemma}\label{lem:even_stevens}
Fix an odd square-free $k$ and suppose every integer $n\geq 108$ can be written as the sum of a prime $2 < p < n$ and a square-free number coprime to $k$. 
Then, every even integer $n\geq 108$ can also be written as the sum of a prime $p < n$ and a square-free number coprime to $2k$.
\end{lemma}

\begin{proof}
By our assumption, every even integer $n \geq 108$ admits a representation $n=p+s_k$ for some prime $2 < p < n$ and square-free $s_k$ such that $(s_k,k) = 1$. Since $p$ is odd and $n$ is even, it automatically follows that $(s_k,2k) = 1$.
\end{proof}

Next, to reduce the analytic burden in the proof of Theorem~\ref{thm:main}, we verify the result for every $n \leq 2\cdot 10^{12}$ with odd square-free $k$ satisfying $\omega(k)\leq 5$ using computations. Our result is presented below. All scripts and data are available in the accompanying repository \cite{hoare2026code}.

\begin{lemma}\label{lem:computations}
Fix any odd square-free $k$ with $\omega(k)\leq 5$. Every integer $108\leq n \leq 2\cdot 10^{12}$ (of either parity) is a sum of a prime $2 < p < n$ and a square-free number coprime to $k$. 
\end{lemma}

\begin{proof}
Full details of these computations are given in Section \ref{sec:computations}.
\end{proof}

For any odd square-free $k$ with $\omega(k)\leq 5$, all that remains is to prove every integer $n > 2\cdot 10^{12}$ can be written as the sum of a prime $2 < p < n$ and a square-free number coprime to $k$. Therefore, it suffices to prove 
\begin{equation}\label{eqn:sufficient_condition}
    R_k(n) > \log{2}
\end{equation}
for every such $n$. To this end, we prove the following result, which reduces the problem to establishing an explicit lower bound for $R_{k/g}(n)$ such that $(n,k/g) = 1$ and $g = (n,k)$. 

\begin{lemma}\label{lem:gcd}
Let $k$ be odd and square-free and $g=(n,k)$. Then, we have $(n,k/g) = 1$ and
\begin{equation*}
    R_k(n) \geq R_{k/g}(n) - \log{g} .
\end{equation*}
\end{lemma}

\begin{proof}
If $g = (n,k) = 1$, then the result is immediate, so we assume $g > 1$ without loss of generality. By our assumptions, we also have $g$ is square-free in this case. Note that
\begin{equation*}
    R_{k/g}(n)
    %= \sum_{e \mid g} \sum_{\substack{p < n \\ (n-p,k/g) = 1 \\ (n-p,g) = e}} \mu^2(n-p) \log{p}
    = R_k(n) + \sum_{\substack{d \mid g \\ d > 1}} \sum_{\substack{p < n \\ (n-p,k/g) = 1 \\ (n-p,g) = d}} \mu^2(n-p) \log{p} .
\end{equation*}
If $d > 1$, $d \mid g$, and $d \mid n-p$ for a prime $p<n$, then $d\mid n$ forces $d\mid p$. Hence, we must have $p = d$, which can only occur when $d$ is itself prime. It follows that
\begin{equation*}
    R_{k/g}(n) - R_k(n)
    \leq \sum_{q \mid g} \sum_{\substack{p < n \\ (n-p,k) = q}} \mu^2(n-p) \log{p} 
    \leq \sum_{q \mid g} \log{q} 
    %= \log\prod_{q \mid g} q
    = \log{g} .
\end{equation*}
The second claim follows upon rearranging this inequality. The first claim follows, because every prime $q \mid k/g$ satisfies $q\mid k$ and $q\nmid g$, so $q \nmid n$. 
\end{proof}

Next, we derive a more practical form of the bound in Lemma \ref{lem:gcd}. Here, the key idea is that we can only use analytic theory to establish sufficiently strong explicit lower bounds for $R_m(n)$ when $m$ is sufficiently small, while larger prime factors can be treated by other means. 

\begin{lemma}\label{lem:m_inequlaity}
Suppose $g = (n,k)$, $k$ is odd and square-free, and $m\mid k/g$. We have $(n,m)=1$ and
\begin{align*}
    R_k(n) 
    &\geq R_{m}(n) - \log{g} - \sum_{q \mid k/(gm)} B_q(n) .
\end{align*}
\end{lemma}

\begin{proof}
Using Lemma \ref{lem:gcd}, we have $R_k(n) \geq R_{k/g}(n) - \log{g}$, where $(n,k/g) = 1$. We also have $R_{k/g}(n) \leq R_{m}(n)$ and $(n,m) = 1$, since
\begin{align*}
    R_{m}(n) 
    &= R_{k/g}(n) + \sum_{\substack{p < n \\ (n-p,m)=1 \\ (n-p,k/(gm))>1}} \mu^2(n-p) \log{p} .
    %&= R_{k/g}(n) + \sum_{d \mid k/(gm)} \sum_{\substack{p < n \\ (n-p,m)=1 \\ (n-p,k/(gm)) = d}} \mu^2(n-p) \log{p} . 
\end{align*}
If $(n-p,k/(gm)) > 1$, then $q \mid n - p$ for some prime $q \mid k/(gm)$. Therefore, \begin{align*}
    R_{m}(n) 
    \leq R_{k/g}(n) + \sum_{q \mid k/(gm)} B_q(n) . 
\end{align*}
Upon combining observations, the result follows naturally.
\end{proof}

In the following result, we apply our earlier bounds for $R_m(n)$ from Theorem \ref{thm:Rm_bounds_new} to prove the result for odd square-free $k$ such that $p\mid k \implies p \geq 11$. 

\begin{corollary}\label{cor:nosmallprimefactors}
Suppose $n \geq n_0 \geq 2\cdot 10^{12}$, $g = (n,k)$, $k$ is odd and square-free, $m\mid k/g$, and 
\begin{equation*}
    c_q(n) = 
    \begin{cases}
        \frac{1}{q} + \frac{1}{420\log{n}} &\text{if $q \leq 100$,} \\
        \frac{1}{q-1} + \frac{1}{160\log{n}} &\text{if $100 < q \leq 10^5$,} \\
        0.000041 &\text{if $q > 10^5$.} 
    \end{cases}
\end{equation*}
In addition, suppose that $\omega(k) \leq 5$ and $p\mid k \implies p \geq 11$. For every $n \geq n_0$, there is a prime $2 < p < n$ such that $n - p$ is square-free and $(n-p,k)=1$. 
\end{corollary}

\begin{proof}
Using Lemma \ref{lem:m_inequlaity}, we have
\begin{align*}
    R_k(n) 
    &\geq R_{m}(n) - \log{g} - \sum_{q \mid k/(gm)} B_q(n) .
\end{align*}
Subsequently, it follows from the upper bounds in Lemma \ref{lem:upper_bounds} that
\begin{equation*}
    R_k(n) 
    \geq R_{m}(n) - \log{g} - n \sum_{q \mid k/(gm)} c_q(n) .
\end{equation*}
It suffices to prove the result for $k = q_1 q_2 q_3 q_4 q_5$ such that $q_{i+1} > q_{i} \geq 11$, because $k_1 \mid k_2 \implies R_{k_1}(n) \geq R_{k_2}(n)$. For such $k$, it further suffices to verify \eqref{eqn:sufficient_condition} holds for every $n\geq n_0$. Therefore, putting $m = 1$, the result is proved for every $k$ satisfying
\begin{equation*}
    \frac{R(n)}{n} > \frac{\log(2g)}{n} + \sum_{q \mid k/g} c_q(n) .
\end{equation*}
%Next, we apply the computations in Theorem \ref{thm:Rm_bounds}, to cover all possible combinations for $k$. 
Since we have $q_1 \geq 11$ by assumption, it follows from the definition of $c_q(n)$ that
\begin{align*}
    \frac{\log(2g)}{n} + \sum_{q \mid k/g} c_q(n) 
    &\leq \frac{\log{2}}{n_0} + \sum_{q\mid 11\cdot 13\cdot 17\cdot 19\cdot 23} c_{q}(n_0) 
    < 0.3231\ldots .
\end{align*}
This upper bound holds, because the worst case scenario is when $g = 1$ and $k = 11\cdot 13\cdot 17\cdot 19\cdot 23$. Since Theorem \ref{thm:Rm_bounds_new} certifies $R(n) > 0.336775 n$ for every $n \geq 2\cdot 10^{12}$, the result is proved for every $k$ under consideration.
\end{proof}

All that remains is to prove the following result, in which we combine Lemma \ref{lem:m_inequlaity} with Propositions \ref{prop:estimate} and \ref{prop:estimate_Bq} to handle odd square-free $k$ with prime divisors in $\{3,5,7\}$. 

\begin{corollary}\label{cor:smallprimefactors}
Suppose $k$ is odd and square-free such that $\omega(k) \leq 5$ and $p\mid k$ for at least one prime $p\in\{3,5,7\}$, and let $n \geq n_0 = 2\cdot 10^{12}$ and $g = (n,k)$. Then there is a prime $2 < p < n$ such that $n - p$ is square-free and $(n-p,k)=1$.
\end{corollary}

\begin{proof}
For analogous reasons to above, it suffices to prove the result for $k = q_1 q_2 q_3 q_4 q_5$ such that $q_{i+1} > q_{i} \geq 3$ are primes. For each such $k$, choose $m = q_1\cdots q_j \in\{3,5,7,15,21,35,105\}$ so that $(m,n)=1$. By Lemma \ref{lem:m_inequlaity}, \eqref{eqn:sufficient_condition} is true when 
\begin{equation}\label{eqn:equivalent_problem}
    R_m(n) - \sum_{q\mid k/(gm)} B_q(n) > \log(2g) ,
\end{equation}
where $g = (n,k)$. 

The case $g=1$ gives the worst case in what follows. Indeed, if a prime $q\mid k$ also divides $g=(n,k)$, then the corresponding non-negative term $B_q(n)$ is absent from the sum in \eqref{eqn:sufficient_condition}. So, taking $g>1$ can only improve this part of the lower bound, while introducing the comparatively small additional term $\log g$. The arguments below remain valid with this additional term, so it suffices to consider $g=1$, and hence $(n,k)=1$.

We first apply Theorem \ref{thm:Rm_bounds_new} and Lemma \ref{lem:upper_bounds}. For each admissible $m$, let $\alpha_m>0$ be such that $R_m(n)>\alpha_m n$ for every $n\geq n_0$. Since $B_q(n)/n\leq c_q(n)$, the condition \eqref{eqn:equivalent_problem} follows whenever 
\begin{equation}\label{eqn:elementary}
    \alpha_m> \frac{\log(2g)}{n} +\sum_{q\mid k/(gm)}c_q(n).  
\end{equation} 
In particular, when $g=1$ and $k/m=q_{j+1}\cdots q_5$, this becomes 
\begin{equation*}
    \alpha_m > \frac{\log{2}}{n} +\sum_{i=j+1}^{5} c_{q_i}(n) .
\end{equation*}

Since $c_q(n)$ is non-increasing as $q$ increases, once the inequality \eqref{eqn:elementary} holds for a given choice of the remaining primes $q_{j+1},\ldots,q_5$, it also holds when any of these primes is replaced by a larger prime. Hence, for each $m$, it suffices to locate the least admissible prime configurations for which the inequality holds; the configurations lying below these thresholds are then the only cases remaining to be treated. Applying \eqref{eqn:elementary} establishes \eqref{eqn:equivalent_problem} for all choices of odd square-free $k$ except the following configurations: %\eslcomment{The updates that were here, I did not agree with, because they concealed the key point: that increasing $g$ improves the bound overall, so take $g=1$. This claim should be trivial to our intended readers, who are likely to be experts in the field.}
% After update (we disagree on these so I reverted them!)
%It suffices to assume $g=1$. Indeed, a prime factor of $g$ dividing $k/m$ removes the corresponding non-negative term from the sum over $q\mid k/(gm)$, while a prime factor of $g$ in $\{3,5,7\}$ replaces $m$ by a proper divisor $m'$ of $m$, and \purple{$\alpha_{m'}>\alpha_m+0.03$ by Theorem \ref{thm:Rm_bounds_new}}\eslcomment{I don't see how we can make this claim; the 0.03 comes from nowhere?}; in either case, the additional term \purple{$\log(g)/n\leq(\log{n})/n<10^{-10}$}\eslcomment{This reads now like two disjoint points due to over-explaining IMO; the main point is that taking larger $g$ invariably saves you more than you lose, so take $g=1$ for the worst case scenario.} is negligible compared with the resulting saving. Since $c_q(n)$ is non-increasing as $q$ increases, once the inequality \eqref{eqn:elementary} holds for a given choice of the remaining primes $q_{j+1},\ldots,q_5$, it also holds when any of these primes is replaced by a larger prime. Hence, for each $m$, it suffices to locate the least prime $q_{j+1}$ for which the inequality holds when $q_{j+1},\ldots,q_5$ are consecutive primes, since it then holds for every configuration whose least prime is at least as large. Applying \eqref{eqn:elementary} in this way establishes \eqref{eqn:equivalent_problem} for all choices of odd square-free $k$ except those for which $q_{j+1}$, the least prime factor of $k/m$, begins one of the following configurations of consecutive primes:
\begin{equation*}
\begin{array}{c|c|c} 
    \text{Case} & m & \text{prime factors of }k/m\\ 
    \hline 
    1 & 3 & (11,13,17,19), (13,17,19,23)\\ 
    2 & 5 & (11,13,17,19)\\ 
    3 & 7 & (11,13,17,19)\\ 
    4 & 15 & (11,13,17), (13,17,19)\\ 
    5 & 21 & (11,13,17), (13,17,19)\\ 
    6 & 35 & (11,13,17)\\ 
    7 & 105 & (11,13), (13,17) 
\end{array} 
\end{equation*}
%Equivalently, the corresponding values of $k$ are 
%\begin{align*}
%    &7293,\ 12597,\ 12155,\ 17017,\ 2145,\ 3315,\ 4845,\ 3003,\\ 
%    &\qquad 4641,\ 6783,\ 5005,\ 7735,\ 1155,\ 1365,\ 1785,\ \text{and}\ 1995.
%\end{align*}

We now treat the remaining configurations using Propositions \ref{prop:estimate} and \ref{prop:estimate_Bq}. Assume the notation of these propositions and suppose $m$, $q_i$ are fixed to satisfy one of the assumptions in Cases 1--7. 
For such $m$, $k$, and $n\geq n_0$, Proposition \ref{prop:estimate} proves $R_m(n) > \alpha_m n$ such that
\begin{equation*}
    \alpha_m 
    = \prod_{q\mid m} \frac{q-2}{q-1} \prod_{p\nmid mn} \frac{p^2 - p -1}{p^2-p} 
    - \mathfrak{E}_1(m,n,c,A,Z) ,
\end{equation*}
in which $A \in (0,1/2)$. Simultaneously, for each prime $q\mid k/m$ and $n\geq n_0$, Proposition \ref{prop:estimate_Bq} proves $B_q(n) < \beta_q n$ such that
\begin{equation*}
    \beta_q 
    = \frac{1}{q} \prod_{p\nmid q n} \frac{p^2 - p -1}{p^2-p} 
    + \mathfrak{E}_2(q,n,c_1,c_2,A_q,Z_1,Z_2) ,
\end{equation*}
in which $A_q \in (0,1/2)$ and
\begin{align*}
    \mathfrak{E}_2(q,n,c_1,c_2,A,Z_1,Z_2)
    &= \sum_{i=1}^{2} \mathcal{E}_i(n,c_i,Z_i,q) 
    + \left( q n^{-2A} + n^{-A} + \frac{n^{A-1}}{q} \right) \log{n} .
\end{align*}
Therefore, \eqref{eqn:equivalent_problem} holds for every $n \geq n_0$ satisfying
\begin{equation}\label{eqn:suff_cond_lr}
\begin{split}
    \left(\prod_{q\mid m} \frac{q^2 - 2q}{q^2-q-1} - \sum_{q\mid k/m} \frac{q-1}{q^2-q-1} \right) \prod_{p\nmid n} \frac{p^2 - p -1}{p^2-p} 
    &> \frac{\log{2}}{n} + \mathfrak{E}_1(m,n,c,A,Z) \\
    &\quad + \sum_{q\mid k/m} \mathfrak{E}_2(q,n,c_1,c_2,A_q,Z_1,Z_2) .
\end{split}
\end{equation}
For each case under consideration, we have
\begin{equation*}
    \prod_{q\mid m} \frac{q^2 - 2q}{q^2-q-1} > \sum_{q\mid k/m} \frac{q-1}{q^2-q-1} , 
\end{equation*}
so the coefficient in the left-hand side of \eqref{eqn:suff_cond_lr} is positive, and hence we can assert the standard inequality $$\prod_{p\nmid n} \frac{p^2 - p -1}{p^2-p} > \Cart.$$ Further, since $\mathfrak{E}_1$ and $\mathfrak{E}_2$ decrease on $n\geq n_0$ for suitable fixed parameter choices, it suffices in each configuration of Cases 1--7 to take $n=n_0$. To ensure we use as many of the prime number theorem computations as possible in this calculation, we also assert
\begin{equation*}
    c = \left\lfloor \sqrt{\frac{10^5}{m}} \right\rfloor , \quad 
    c_1 = \left\lfloor \sqrt{\frac{10^5}{q}} \right\rfloor , \quad 
    c_2 = \left\lfloor \frac{10^{5/2}}{q} \right\rfloor , \quad 
    Z = 10^5 , \quad 
    Z_1 = Z_2 = \min\left\{\left\lfloor \frac{n_0^{A_q}}{q} \right\rfloor, 10^5\right\} ,
\end{equation*}%\eslcomment{I've replaced this with a minimum function, because the eventual optimised choices for $Z_1$ and $Z_2$. Updating the definition of $Z_i$ without the minimum statement is problematic for the optimisation process, because $A_q$ are chosen optimally and require $Z_i$ to be fixed first.}
the last being the largest value that the hypothesis $q Z_i \leq n_0^{A}$ of Proposition~\ref{prop:estimate_Bq} allows.
For each fixed $m$, we choose $A$, and for each prime $q\mid k/m$, we choose $A_q$, so as to minimise the corresponding error terms at $n=n_0$. The resulting values are recorded in Table \ref{tab:remaining_cases}. In every row, the computed lower bound for the left-hand side of \eqref{eqn:suff_cond_lr} exceeds the corresponding upper bound for its right-hand side. Therefore, \eqref{eqn:suff_cond_lr} holds for every configuration listed in Cases 1--7.

It remains to treat $k$ with the same $m$ and the same least prime $q_{j+1}$ as one of these configurations, say $q_{j+1}<q_{j+2}^{\ast}<\cdots<q_5^{\ast}$, so that $q_i\geq q_i^{\ast}$ for $j+1<i\leq 5$. Since $\prod_{p\nmid n}\frac{p^2-p-1}{p^2-p}>\Cart$ and the coefficient on the left-hand side of \eqref{eqn:suff_cond_lr} is positive, \eqref{eqn:suff_cond_lr} follows at $n=n_0$ from
\begin{equation*}
    \Cart\prod_{q\mid m}\frac{q^2-2q}{q^2-q-1} > \frac{\log{2}}{n_0} + \mathfrak{E}_1(m,n_0,c,A,Z) + \sum_{q\mid k/m} h(q) ,
\end{equation*}
where $h(q)=\Cart\,(q-1)/(q^2-q-1)+\mathfrak{E}_2(q,n_0,c_1,c_2,A_q,Z_1,Z_2)$ is the contribution of the prime $q$. By Lemma \ref{lem:upper_bounds}, any $h(q)$ may be replaced by $c_q(n_0)$, which is non-increasing in $q$, and the coefficient stays positive as $(q-1)/(q^2-q-1)$ decreases in $q$. For each row of Table \ref{tab:remaining_cases} and each $j+1<i\leq 5$, every prime $q>q_i^{\ast}$ has a contribution at most that of $q_i^{\ast}$ in that row: through $h(q)$, with its own optimal $A_q$, when $q\leq 37$, and through $c_q(n_0)\leq c_{41}(n_0)$ when $q\geq 41$. This is verified in \cite{hoare2026code}. Hence the right-hand side of the displayed inequality for $k$ is at most that for the listed configuration, so it holds for $k$ too, and hence so does \eqref{eqn:equivalent_problem}, which completes the proof.
\end{proof}

\begin{table}[] 
\centering 
\begin{tabular}{|c|c|c|c|c|c|}
    \hline 
    $m$ & $k$ & $A$ & $(A_q)_{q\mid k/m}$ & LHS of \eqref{eqn:suff_cond_lr} & RHS of \eqref{eqn:suff_cond_lr} \\ 
    \hline 
    $3$ & $138567$ & $0.443717$ & 0.467435, 0.468303, 0.468351, 0.468681 & $0.119296$ & $0.070475$ \\
    $3$ & $289731$ & $0.443601$ & 0.468152, 0.468516, 0.468748, 0.468869 & $0.137312$ & $0.066038$ \\
    $5$ & $230945$ & $0.439830$ & 0.467916, 0.468116, 0.468559, 0.468827 & $0.190150$ & $0.079321$ \\
    $7$ & $323323$ & $0.440037$ & 0.467856, 0.468062, 0.468666, 0.468659 & $0.214153$ & $0.086214$ \\
    $15$ & $36465$ & $0.461550$ & 0.467945, 0.468108, 0.468582 & $0.091799$ & $0.056884$ \\
    $15$ & $62985$ & $0.461715$ & 0.468068, 0.468585, 0.468776 & $0.106367$ & $0.053387$ \\
    $21$ & $51051$ & $0.461936$ & 0.467830, 0.468094, 0.468672 & $0.106200$ & $0.061128$ \\
    $21$ & $88179$ & $0.461906$ & 0.468284, 0.468527, 0.468819 & $0.120768$ & $0.057630$ \\
    $35$ & $85085$ & $0.458677$ & 0.468142, 0.468405, 0.468491 & $0.166686$ & $0.084985$ \\
    $105$ & $15015$ & $0.475572$ & 0.468015, 0.468364 & $0.087955$ & $0.056593$ \\
    $105$ & $23205$ & $0.475571$ & 0.468355, 0.468543 & $0.100184$ & $0.053545$ \\
    \hline 
\end{tabular} 
\caption{Computations at $n = n_0 = 2\cdot 10^{12}$ to verify the remaining configurations. } 
\label{tab:remaining_cases} 
\end{table}

\begin{remark}
For each row, the parameters $A$ and $A_q$ have been chosen optimally using the \texttt{differential\_evolution} routine in Python and then rounded to six decimal places, and the right-hand side is evaluated at these rounded values. All subsequent calculations were performed to \(120\) decimal places using the \texttt{mpmath} library. In Table~\ref{tab:remaining_cases}, the computed lower bounds for the left-hand side of \eqref{eqn:suff_cond_lr} are rounded down to six decimal places, while the corresponding upper bounds for the right-hand side are rounded up to six decimal places.
\end{remark}

\begin{proof}[Proof of Theorem \ref{thm:main}]
By Lemma \ref{lem:computations}, it suffices to prove the result for $n \geq 2\cdot 10^{12}$. By Corollaries \ref{cor:nosmallprimefactors}--\ref{cor:smallprimefactors}, there is a prime $2 < p < n$ such that $n - p$ is square-free and $(n-p,k)=1$ for every such $n$ and odd square-free $k$ satisfying $\omega(k) \leq 5$. This proves the result for all odd $k$, and the result for even $k$ subsequently follows from this and Lemma \ref{lem:even_stevens}. 
\end{proof}

\section{Proof of Proposition \ref{prop:estimate}}\label{sec:Rk_proof}

Let $k$ be odd and square-free, $A\in(0,\tfrac12)$ be real, $n_0 \geq 8\cdot10^9$, $c \geq 1$, $Z > c$ be integers. Recall $\mathbf{1}_{k = 1} = 1$ if $k=1$, and $\mathbf{1}_{k = 1} = 0$ otherwise. For $n \geq n_0$ such that $(n,k) = 1$, Lemma \ref{lem:expansion} tells us
\begin{align*}
    \Bigg| R_k(n)
    &- \sum_{\substack{d\leq\sqrt n\\(d,k)=1}}\mu(d)\sum_{e\mid k}\mu(e)\theta(n;ed^2,n) \Bigg| \leq \mathbf{1}_{k = 1} \log{n} \sum_{d \leq \sqrt{n}} \mu^2(d) ,
\end{align*}
in which $\widehat{G}_k(n,d) = \sum_{e\mid k}\mu(e)\theta(n;ed^2,n)$ and
\begin{align*}
    \sum_{\substack{d\leq\sqrt n\\(d,k)=1}}\mu(d)\sum_{e\mid k}\mu(e)\theta(n;ed^2,n) 
    &= \Bigg(\sum_{\substack{d\leq c\\(d,kn)=1}} + \sum_{\substack{c < d\leq n^{A}/\sqrt{k}\\(d,kn)=1}} + \sum_{\substack{d \leq n^{A}/\sqrt{k} \\(d,k) = 1 \\(d,n) > 1}} + \sum_{\substack{n^{A}/\sqrt{k} < d \leq \sqrt{n} \\ (d,k) = 1}}\Bigg) \mu(d) \widehat{G}_k(n,d) .
\end{align*}
Now, we bound each of these sums independently. 

%\subsubsection*{First sum}
\medskip\noindent\textsc{First sum:} 
Assume $c$ is chosen such that $1\leq c^2 \leq 10^5 / k$. Theorems \ref{thm:lethbridge_thm}-\ref{thm:BennettEtAl} tell us that if $n \geq n_0$, $m \leq 10^5$, and $(n,m) = 1$, then we can define a non-increasing function $E(m,n)$ on $n\geq n_0$ satisfying
\begin{equation}\label{eqn:rf}
    \left| \theta(n;m,n) - \frac{n}{\varphi(m)} \right| \leq \frac{E(m,n) n}{\log{n}} .
\end{equation}
From \eqref{eqn:rf}, for every $n \geq n_0$ we have
\begin{align*}
    \Bigg| \frac{1}{n} \sum_{\substack{d\leq c\\(d,kn)=1}} \mu(d) \widehat{G}_k(n,d) 
    - \sum_{\substack{d\leq c\\(d,kn)=1}} \frac{\mu(d)}{\varphi(d^2)} \sum_{e\mid k}\frac{\mu(e)}{\varphi(e)} \Bigg| 
    &\leq \frac{1}{\log{n}} \sum_{\substack{d\leq c\\(d,kn)=1}} \mu^2(d) \sum_{e\mid k} E(ed^2,n) \\
    &\leq \frac{\Sigma_1(c,k)}{\log{n}}.
\end{align*} 

%\subsubsection*{Second sum}
\medskip\noindent\textsc{Second sum:} 
Consider each $c < d \leq n^A/\sqrt{k}$ satisfying $(d,kn)=1$. By definition we have
\begin{equation*}
    \widehat{G}_k(n,d)
    = \sum_{\substack{p < n\\ p\equiv n\Mod{d^2} \\ (n-p,k) = 1}} \log{p} \geq 0 .
\end{equation*}
We split the sum according to whether $p\mid k$. A prime $p\mid k$ is one of the primes $q\mid k$ itself, so
\begin{align*}
    \widehat{G}_k(n,d)
    &= \sum_{\substack{p\nmid k,~p < n \\ p\equiv n\Mod{d^2}\\ p\not\equiv n\Mod{q}\ \forall q\mid k}} \log{p}
    + \sum_{\substack{p\mid k, \, p<n\\ p\equiv n\Mod{d^2}\\ p\not\equiv n\Mod{q}\ \forall q\mid k}} \log{p} \\
    &\leq \sum_{\substack{p\nmid k,~p < n \\ p\equiv n\Mod{d^2}\\ p\not\equiv n\Mod{q}\ \forall q\mid k}} \log{p}
    + \underbrace{\sum_{\substack{p \mid k}} \log{p}}_{= \log{k}} .
\end{align*}
For each $q\mid k$, the condition $p\nmid k$ excludes the residue class $0\Mod{q}$, while $p\not\equiv n\Mod{q}$ excludes the class $n\Mod{q}$. Since $(n,k)=1$, we have $n\not\equiv 0\pmod q$, so these are two distinct classes. Hence, there are exactly $q-2$ admissible residue classes modulo $q$. 
Since $(d,k)=1$, the moduli $d^2$ and $q$ for $q\mid k$ are pairwise coprime. The Chinese remainder theorem therefore says that, for any choice of an admissible residue class modulo each $q\mid k$, there is a unique residue class modulo $kd^2$ that satisfies all of these conditions together with the fixed condition $p\equiv n\pmod{d^2}$. Thus, the $q-2$ choices for each $q\mid k$ can be made independently, and each different combination gives a different residue class modulo $kd^2$. Hence there are exactly
\begin{equation*}
    \prod_{q\mid k}(q-2)
\end{equation*}
admissible reduced residue classes modulo $kd^2$. It follows from these observations, \eqref{eqn:BrunTitchmarsh}, and $kd^2 \leq n^{2A}$ that
\begin{align*}
    \widehat{G}_k(n,d) 
    &\leq \prod_{q\mid k}(q-2) \max_{\substack{a\Mod{kd^2}\\(a,kd)=1}} \theta(n;kd^2,a) + \log{k} \\
    &\leq \log{n} \prod_{q\mid k}(q-2) \max_{\substack{a\Mod{kd^2}\\(a,kd)=1}} \pi(n;kd^2,a) + \log{k} \\
    &\leq \frac{2 n\log{n}}{\varphi(kd^2) \log(n/(kd^2))} \prod_{q\mid k}(q-2) + \log{k} \\
    &= \frac{2 n}{\varphi(d^2)} \left(1 - \frac{\log{(kd^2)}}{\log{n}}\right)^{-1} \prod_{q\mid k} \frac{q-2}{q-1} + \log{k} .
\end{align*}
It follows that
\begin{align*}
    \Bigg| \sum_{\substack{c < d\leq n^{A}/\sqrt{k}\\(d,kn)=1}} \mu(d) \widehat{G}_k(n,d) \Bigg|
    &\leq 2n \prod_{q\mid k} \frac{q-2}{q-1} \sum_{\substack{c < d\leq n^{A}/\sqrt{k}\\(d,kn)=1}} \frac{\mu^2(d)}{\varphi(d^2)} \left(1 - \frac{\log{(kd^2)}}{\log{n}}\right)^{-1} 
    + \log{k} \sum_{\substack{c < d\leq n^{A}/\sqrt{k}\\(d,kn)=1}} \mu^2(d) \\
    &\leq 2n \prod_{q\mid k} \frac{q-2}{q-1} \sum_{\substack{c < d\leq n^{A}/\sqrt{k}\\(d,kn)=1}} \frac{\mu^2(d)}{\varphi(d^2)} \left(1 - \frac{\log{(kd^2)}}{\log{n}}\right)^{-1} 
    + \frac{n^{A} \log{k}}{\sqrt{k}} .
\end{align*}

%\subsubsection*{Third sum}
\medskip\noindent\textsc{Third sum:} 
If $(d,n) > 1$ in the range $d \leq n^A/\sqrt{k}$, then we also have $\theta(n;ed^2,n) \leq \log{n}$, because there is at most one prime which could satisfy the congruence $n\equiv p\Mod{ed^2}$. It follows that
\begin{align*}
    \Bigg| \frac{1}{n} \sum_{\substack{d \leq n^A/\sqrt{k} \\ (d,k)=1 \\(d,n) > 1}} \mu(d) \widehat{G}_k(n,d) \Bigg|
    \leq \frac{\log{n}}{n} \sum_{\substack{d \leq n^A/\sqrt{k}\\(d,n) > 1}} \mu^2(d) \sum_{e\mid k}\mu^2(e) 
    &\leq \frac{2^{\omega(k)} \log{n}}{n} \sum_{\substack{d \leq n^A/\sqrt{k}}} \mu^2(d) \\
    &< \frac{2^{\omega(k)} n^{A-1} \log{n}}{\sqrt{k}} .
\end{align*}

%\subsubsection*{Fourth sum}
\medskip\noindent\textsc{Fourth sum:} 
The trivial bound is
\begin{equation}\label{eqn:trivial_bound}
    \pi(n;ed^2,n) 
    \leq \left\lceil \frac{n}{ed^2} \right\rceil
    \leq \frac{n}{ed^2} + 1 .
\end{equation}
We apply this to see
\begin{align*}
    \Bigg| \frac{1}{n\log{n}} \sum_{n^A/\sqrt{k} < d \leq \sqrt{n}} &\mu(d) \widehat{G}_k(n,d) \Bigg| \\
    &\leq \sum_{n^A/\sqrt{k} < d \leq \sqrt{n}} \frac{\mu^2(d)}{d^2} \sum_{e\mid k} \frac{\mu^2(e)}{e} + \frac{1}{n} \sum_{n^A/\sqrt{k} < d \leq \sqrt{n}} \mu^2(d) \sum_{e\mid k} \mu^2(e) \\
    &\leq \prod_{q\mid k} \left(\frac{q+1}{q}\right) \sum_{n^A/\sqrt{k} < d \leq \sqrt{n}} \frac{\mu^2(d)}{d^2} + \frac{2^{\omega(k)}}{\sqrt{n}} . %\\
    %&\leq \frac{1}{2k} \prod_{q\mid k} (q+1) \sum_{n^A/\sqrt{k} < d \leq \sqrt{n}} \int_{d}^{\infty} \frac{dt}{t^3} + \frac{2^{\omega(k)}}{\sqrt{n}} \\
    %&< \frac{n^{-A}}{\sqrt{k}} \prod_{q\mid k} (q+1) + \frac{2^{\omega(k)}}{\sqrt{n}} .
\end{align*}
Since
\begin{equation*}
    \sum_{n^A/\sqrt{k} < d \leq \sqrt{n}} \frac{\mu^2(d)}{d^2} 
    \leq \sum_{d > n^A/\sqrt{k}} \frac{1}{d^2} 
    \leq \int_{n^A/\sqrt{k}}^{\infty} \frac{dt}{(t-1)^2}
    = \left(\frac{n^A}{\sqrt{k}}-1\right)^{-1} ,
\end{equation*}
this bound becomes
\begin{align*}
    \Bigg| \frac{1}{n\log{n}} \sum_{n^A/\sqrt{k} < d \leq \sqrt{n}} \mu(d) \widehat{G}_k(n,d) \Bigg| 
    &\leq \left(\frac{n^A}{\sqrt{k}}-1\right)^{-1} \prod_{q\mid k} \left(\frac{q+1}{q}\right) + \frac{2^{\omega(k)}}{\sqrt{n}} .
\end{align*}

\medskip\noindent\textsc{Combination:} 
Combine observations to see
\begin{align*}
    \Bigg| \frac{R_k(n)}{n} - \prod_{q\mid k} \frac{q-2}{q-1} \sum_{\substack{d\leq c\\(d,kn)=1}} \frac{\mu(d)}{\varphi(d^2)} \Bigg|
    &\leq \frac{\Sigma_1(c,k)}{\log{n}} + \frac{n^{A-1} \log{k}}{\sqrt{k}}\\
    &\quad+ 2 \prod_{q\mid k} \frac{q-2}{q-1} \sum_{\substack{c < d\leq n^{A}/\sqrt{k}\\(d,kn)=1}} \frac{\mu^2(d)}{\varphi(d^2)} \left(1 - \frac{\log{(kd^2)}}{\log{n}}\right)^{-1} \\
    &\quad+ \Bigg(\frac{2^{\omega(k)} n^{A-1}}{\sqrt{k}} 
    + \left(\frac{n^A}{\sqrt{k}}-1\right)^{-1} \prod_{q\mid k} \left(\frac{q+1}{q}\right) 
    + \frac{2^{\omega(k)}}{\sqrt{n}} \Bigg) \log{n} .
\end{align*}
Finally, we recall a bound from Ramar\'e \cite[Lem.~3.10]{ramare1996primes}, which states
\begin{equation}\label{eqn:Ramare}
    \sum_{d>Z} \frac{\mu^2(d)}{\varphi(d^2)} \leq \frac{4}{Z}.
\end{equation} 
It follows from \eqref{eqn:Ramare} that
\begin{equation}\label{eqn:Ramare_applied_1}
    \Bigg| \sum_{\substack{d\leq c\\(d,kn)=1}} \frac{\mu(d)}{\varphi(d^2)} - \prod_{p\nmid kn} \left( 1 - \frac{1}{p(p-1)} \right) \Bigg| 
    \leq \sum_{\substack{d > c\\(d,kn)=1}} \frac{\mu^2(d)}{\varphi(d^2)}
    \leq \sum_{\substack{c < d \leq Z \\(d,kn)=1}} \frac{\mu^2(d)}{\varphi(d^2)} + \frac{4}{Z}
    \leq \Sigma_2(c,Z,k) 
\end{equation}
and
\begin{align}
    \sum_{\substack{c < d\leq n^{A}/\sqrt{k}\\(d,kn)=1}} \frac{\mu^2(d)}{\varphi(d^2)} \left(1 - \frac{\log{(kd^2)}}{\log{n}}\right)^{-1}
    &\leq \sum_{\substack{c < d\leq Z\\(d,kn)=1}} \frac{\mu^2(d)}{\varphi(d^2)} \left(1 - \frac{\log{(kd^2)}}{\log{n}}\right)^{-1} 
    + \frac{1}{1-2A} \sum_{\substack{d > Z\\(d,k)=1}} \frac{\mu^2(d)}{\varphi(d^2)} \nonumber \\
    &\leq \Sigma_3(c,Z,k) 
    + \frac{4}{Z(1-2A)} . \label{eqn:Ramare_applied_2}
\end{align}
Upon combining observations, the result follows naturally. \qed

\section{Proof of Proposition \ref{prop:estimate_Bq}}\label{sec:proof_Bq}

Suppose $n \geq n_0 \geq 8\cdot 10^9$ and let $q$ be an odd prime such that $(n,q) = 1$. 
Write $\theta^{\ast}(n;m,n)$ for the sum defining $\theta(n;m,n)$ restricted to primes $p<n$, so that the two differ only when $n$ is prime. It follows from \eqref{eqn:handy_identities} that
\begin{equation*}
    B_q(n) 
    %= \sum_{\substack{p < n \\ q\mid n-p}} \mu^2(n-p) \log{p}
    = \sum_{d^2\leq n} \mu(d) \theta^{\ast}(n;\lcm(q,d^2),n)
    = \Bigg(\sum_{\substack{d\leq\sqrt{n} \\ q\nmid d}} + \sum_{\substack{d\leq\sqrt{n} \\ q\mid d}} \Bigg) \mu(d) \theta^{\ast}(n;\lcm(q,d^2),n) .
\end{equation*}
If $q\mid d$ and $\mu(d) \neq 0$, then $d = qb$ for some $b$ satisfying $q\nmid b$. It follows that $\lcm(q,d^2) = d^2 = q^2 b^2$ and $\mu(d) = - \mu(b)$. Each summand is zero when $\lcm(q,d^2) > n$, so it follows that
\begin{align*}
    B_q(n) 
    &= \sum_{\substack{q d^2\leq n \\ (d,q) = 1}} \mu(d) \theta^{\ast}(n;qd^2,n) - \sum_{\substack{(q b)^2\leq n \\ (b,q) = 1}} \mu(b) \theta^{\ast}(n;(qb)^2,n) \\
    &= \sum_{\substack{(q d)^2\leq n \\ (d,q) = 1}} \mu(d) (\theta^{\ast}(n;qd^2,n) - \theta^{\ast}(n;(qd)^2,n)) + \sum_{\substack{n / q < q d^2\leq n \\ (d,q) = 1}} \mu(d) \theta^{\ast}(n;qd^2,n) .
    %&= \Bigg(\sum_{\substack{d\leq c\\(d,qn)=1}} + \sum_{\substack{c < d \leq n^{A}/\sqrt{q} \\(d,qn)=1}} + \sum_{\substack{qd^2 \leq n^{2A} \\ (d,q) = 1 \\ (d,n) > 1}} + \sum_{\substack{n^{2A} < qd^2 \leq n \\ (d,q) = 1}}\Bigg) \mu(d) \sum_{j = 1}^{q-1} \theta(n;q^2 d^2,n + jqd^2) ,
\end{align*}
Since a prime $p=n$ is counted by both terms of each difference or by neither, we have $\theta^{\ast}(n;qd^2,n)-\theta^{\ast}(n;(qd)^2,n)=\theta(n;qd^2,n)-\theta(n;(qd)^2,n)$, and $0\leq\theta^{\ast}(n;m,n)\leq\theta(n;m,n)$, so we may work with $\theta$ from here on. In addition, we let $A \in (0,1/2)$ be real and note
\begin{align*}
    \sum_{\substack{(q d)^2 \leq n \\ (d,q) = 1}} 
    &= \sum_{\substack{q d\leq n^A \\ (d,q) = 1}} + \sum_{\substack{n^A < q d \leq \sqrt{n} \\ (d,q) = 1}} .
\end{align*}
It follows that
\begin{align*}
    \Bigg| B_q(n) - \sum_{\substack{q d\leq n^A \\ (d,q) = 1}} \mu(d) (\theta(n;qd^2,n) - \theta(n;(qd)^2,n)) \Bigg|
    &\leq \sum_{\substack{n^A < q d \leq \sqrt{nq} \\ (d,q) = 1}} \mu^2(d) \theta(n;qd^2,n) .
    %&= \Bigg(\sum_{\substack{d\leq c\\(d,qn)=1}} + \sum_{\substack{c < d \leq n^{A}/\sqrt{q} \\(d,qn)=1}} + \sum_{\substack{qd^2 \leq n^{2A} \\ (d,q) = 1 \\ (d,n) > 1}} + \sum_{\substack{n^{2A} < qd^2 \leq n \\ (d,q) = 1}}\Bigg) \mu(d) \sum_{j = 1}^{q-1} \theta(n;q^2 d^2,n + jqd^2) ,
\end{align*}
We assume $n^A < \sqrt{nq}$ and $n^{2A} > q$, so the trivial bound \eqref{eqn:trivial_bound} and the integral bound
\begin{equation*}
    \sum_{L < d \leq U} \frac{1}{d^2} \leq \frac{1}{L^2} + \frac{1}{L} - \frac{1}{U} ,
\end{equation*}
which holds for positive $L < U$, imply
\begin{align*}
    \frac{1}{n\log{n}} \Bigg| \sum_{\substack{n^A < q d \leq \sqrt{nq} \\ (d,q) = 1}} \mu^2(d) \theta(n;qd^2,n) \Bigg| 
    &\leq \frac{1}{q} \sum_{\substack{n^A < q d \leq \sqrt{nq} \\ (d,q) = 1}} \frac{\mu^2(d)}{d^2} + \frac{1}{n} \sum_{\substack{n^A < q d \leq \sqrt{nq} \\ (d,q) = 1}} \mu^2(d) \\
    &\leq \frac{1}{q} \sum_{\substack{n^A < q d \leq \sqrt{nq} \\ (d,q) = 1}} \frac{1}{d^2} + \frac{n^{-\frac{1}{2}}}{\sqrt{q}} - \frac{n^{A-1}}{q} \\
    &\leq q n^{-2A} + n^{-A} - \frac{n^{A-1}}{q} .
\end{align*} 
Combining these bounds, we have proved
\begin{align*}
     \Bigg| B_q(n) - \sum_{\substack{q d \leq n^A \\ (d,q) = 1}} \mu(d) (\theta(n;qd^2,n) - \theta(n;(qd)^2,n)) \Bigg|
    &\leq \left( q n^{1-2A} + n^{1-A} - \frac{n^{A}}{q} \right) \log{n} .
\end{align*}
To approximate the main term, we establish the following lemma. 

\begin{lemma}\label{lem:individual_sums}
For $i\in\{1,2\}$, let $Z_i > c_i \geq 1$ be integers satisfying $q^i c_i^2 \leq 10^5$ and $q Z_i \leq n_0^{A}$. For every $n\geq n_0$, we have
\begin{align*}
    \Bigg| \frac{1}{n} \sum_{\substack{q d \leq n^A \\ (d,q) = 1}} \mu(d) \theta(n;q^i d^2,n) - \frac{1}{\varphi(q^i)} \prod_{p\nmid q n} \left( 1 - \frac{1}{p(p-1)} \right) \Bigg|
    &\leq \mathcal{E}_i(n,c_i,Z_i,q) + \frac{n^{A-1}\log{n}}{q} ,
\end{align*}
Recall that $\mathcal{E}_i$ are defined as in Proposition \ref{prop:estimate_Bq}. 
\end{lemma}

\begin{proof}
To begin, note that
\begin{equation*}
    \sum_{\substack{q d \leq n^A \\ (d,q) = 1}} \mu(d) \theta(n;q^i d^2,n)
    = \Bigg(\sum_{\substack{d\leq c_i \\ (d,qn) = 1}} + \sum_{\substack{c_i < d \leq n^A/q \\ (d,qn) = 1}} + \sum_{\substack{q d \leq n^A \\ (d,q) = 1 \\ (d,n) > 1}} \Bigg) \mu(d) \theta(n;q^i d^2,n) .
\end{equation*}
By Theorems \ref{thm:lethbridge_thm}-\ref{thm:BennettEtAl}, \eqref{eqn:rf} holds when $n \geq n_0$, $m \leq 10^5$, and $(n,m) = 1$. Our choices satisfy this condition, so \eqref{eqn:rf} tells us, for every $n \geq n_0$, that
\begin{align*}
    \Bigg| \frac{1}{n} \sum_{\substack{d \leq c_i\\(d,qn)=1}} \mu(d) \theta(n;q^i d^2,n) 
    - \frac{1}{\varphi(q^i)} \sum_{\substack{d\leq c_i\\(d,qn)=1}} \frac{\mu(d)}{\varphi(d^2)} \Bigg| 
    &\leq \frac{1}{\log{n}} \sum_{\substack{d\leq c_i\\(d,q)=1}} \mu^2(d) E(q^id^2,n) .
\end{align*}
Next, the range $q d \leq n^{A}$ guarantees $q^i d^2 \leq q^{i - 2} n^{2A} < n$. Therefore, it follows from the Brun--Titchmarsh inequality \eqref{eqn:BrunTitchmarsh} and \eqref{eqn:Ramare} that
\begin{align*}
    \Bigg| \frac{1}{n} \sum_{\substack{c_i < d \leq n^A/q \\ (d,qn) = 1}} \mu(d) \theta(n;q^i d^2,n) \Bigg|
    &\leq 2 \sum_{\substack{c_i < d \leq n^{A}/q \\(d,q)=1}} \frac{\mu^2(d)}{\varphi(q^i d^2)} \left(1 - \frac{\log(q^i d^2)}{\log{n}}\right)^{-1} \\
    &\leq \frac{2}{\varphi(q^i)} \Bigg( \sum_{\substack{c_i < d \leq Z_i \\(d,q)=1}} \frac{\mu^2(d)}{\varphi(d^2)} \left(1 - \frac{\log(q^i d^2)}{\log{n}}\right)^{-1} + \frac{1}{1-2A} \sum_{\substack{d > Z_i \\(d,q)=1}} \frac{\mu^2(d)}{\varphi(d^2)} \Bigg) \\
    &\leq \frac{2}{\varphi(q^i)} \Bigg( \sum_{\substack{c_i < d \leq Z_i \\(d,q)=1}} \frac{\mu^2(d)}{\varphi(d^2)} \left(1 - \frac{\log(q^i d^2)}{\log{n}}\right)^{-1} + \frac{4}{Z_i (1-2A)} \Bigg) ,
\end{align*}
in which $Z_i > c_i$ is an integer satisfying $Z_i \leq n^A /q$. 
If $(d,n) > 1$ in the range $q d \leq n^{A}$, then $\theta(n;qd^2,n) \leq \log{n}$, and hence
\begin{align*}
    \Bigg| \frac{1}{n\log{n}} \sum_{\substack{q d \leq n^{A} \\(d,q)=1 \\ (d,n)>1}} \mu(d) \theta(n;q^i d^2,n) \Bigg| 
    &\leq \frac{1}{n} \sum_{\substack{q d \leq n^{A} \\ (d,q)=1}} \mu^2(d) 
    \leq \frac{n^{A-1}}{q} .
\end{align*}
Combining observations, we have proved 
\begin{align*}
    &\Bigg| \frac{1}{n} \sum_{\substack{q d \leq n^A \\ (d,q) = 1}} \mu(d) \theta(n;q^i d^2,n) - \frac{1}{\varphi(q^i)} \sum_{\substack{d \leq c_i \\ (d,qn) = 1}} \frac{\mu(d)}{\varphi(d^2)} \Bigg| \\
    &\hspace{2cm}\leq \frac{1}{\log{n}} \sum_{\substack{d\leq c_i\\(d,q)=1}} \mu^2(d) E(q^id^2,n) \\
    &\hspace{2cm}\quad+ \frac{2}{\varphi(q^i)} \Bigg( \sum_{\substack{c_i < d \leq Z_i \\(d,q)=1}} \frac{\mu^2(d)}{\varphi(d^2)} \left(1 - \frac{\log(q^i d^2)}{\log{n}}\right)^{-1} + \frac{4}{Z_i (1-2A)} \Bigg) + \frac{n^{A-1}\log{n}}{q} .
\end{align*}
To complete the proof, recall and apply \eqref{eqn:Ramare_applied_1} with $c = c_i$ and $Z = Z_i$. 
\end{proof}

Apply Lemma \ref{lem:individual_sums} with $i=1$ and $i=2$, assuming the same notation and assumptions, to see for every $n\geq n_0$ that
\begin{align*}
     \Bigg| \frac{B_q(n)}{n} - \left(\frac{1}{\varphi(q)} - \frac{1}{\varphi(q^2)} \right) &\prod_{p\nmid q n} \left( 1 - \frac{1}{p(p-1)} \right) \Bigg| \\
     &\qquad\leq \sum_{i=1}^{2} \mathcal{E}_i(n,c_i,Z_i,q) + \left( q n^{-2A} + n^{-A} + \frac{n^{A-1}}{q} \right) \log{n} .
\end{align*}
The result follows upon noting $\frac{1}{\varphi(q)} - \frac{1}{\varphi(q^2)} = \frac{1}{q}$. \qed

%==============================================================================
\section{Computations}\label{sec:computations}
%==============================================================================

In this section, we describe the computations used to verify Lemma~\ref{lem:computations}. All scripts and data are available in the accompanying repository~\cite{hoare2026code}.

%The range divides at $10^4$. Below it we use the exact criterion described under \emph{The sharp threshold}, which settles every $108\leq n\leq10^4$ directly and also yields the thresholds quoted in the remark following Theorem~\ref{thm:main}. Above it we use a witness device, which is sufficient but not necessary; there the search reports no exceptions.

%For $n>10^4$ the verification rests on a single elementary device. If pairwise coprime square-free numbers $\ell_1,\dots,\ell_t$ all satisfy ``$n-\ell_i$ is prime'', then for any $k$ with $\omega(k)\leq t-1$ at least one $\ell_i$ is coprime to $k$, the $\ell_i$ being pairwise coprime. Each of the at most $t-1$ prime factors of $k$ divides at most one of them, so one survives, giving a representation $n=(n-\ell_i)+\ell_i$. Concretely, \emph{six} pairwise coprime witnesses suffice for $\omega(k)\leq5$, against four for $\omega(k)\leq3$.

\medskip\noindent
\textsc{Case 1:} For even $10^4<n\leq2\cdot10^{12}$ the \emph{three-split search} seeks three distinct Goldbach splits $$n=p_1+P_1=p_2+P_2=p_3+P_3;$$ a shared prime would make two splits coincide, so the six primes are distinct, hence pairwise coprime, and at most five can be prime factors of $k$. Since $n-2$ is even and exceeds $2$, no split uses the prime $2$. Hence, if $P$ is one of the six primes with $(P,k)=1$, then $n=(n-P)+P$ with $n-P$ an odd prime and $P$ square-free and coprime to $k$. Each split supplies two witnesses, so the even side climbs in steps of two: $\omega(k)\leq3$ needs two splits, while $\omega(k)\leq4$ and $\omega(k)\leq5$ both need three. On the even half of the range, then, $\omega(k)\leq5$ costs no more than $\omega(k)\leq4$. The implementation locates the three splits in stages: first using primes $p_i<500$, then over the pre-sieved primes, and finally by exhaustive search when necessary.

\medskip\noindent
\textsc{Case 2:} For odd $10^4<n\leq2\cdot10^{12}$, the search first seeks six distinct odd primes $r_1,\ldots,r_6$ such that $n-2r_i$ is prime for each $i$. Since $k$ is odd and has at most five prime factors, at least one of the $r_i$, say $r$, does not divide $k$. Hence $(2r,k)=1$, and $n=(n-2r)+2r$ gives the required representation, since $2r$ is square-free.

If six such primes are not found in the initial search, a complete fallback search considers primes $2<p<n$, sets $\ell=n-p$, tests $\ell$ for square-freeness, and collects six witnesses with pairwise disjoint odd prime supports. Since $k$ has at most five odd prime factors, at least one of these witnesses is coprime to $k$, and again gives the required representation. Square-freeness is tested by trial division to $B>n^{1/3}$ followed by a residual perfect-square check. The search follows \cite[Lem.~2.5]{lee2025sum}, adapted here to collect six witnesses rather than three.

\medskip\noindent
\textsc{Case 3:} For $108\leq n\leq10^4$, we verify the result directly using the exact covering criterion described below. Put $$W(n)=\{n-p:p<n\text{ prime},\ \mu^2(n-p)=1\},$$ and, for $w\in W(n)$, let $\mathrm{supp}(w)$ be the set of \emph{odd} primes dividing $w$. 
A fixed odd integer $k$ defeats $n$ precisely when every $w\in W(n)$ shares a prime with $k$, or equivalently when the prime factors of $k$ form a hitting set for the family \[ \{\mathrm{supp}(w):w\in W(n)\}. \] Hence, $n$ is good for every odd $k$ with $\omega(k)\leq r$ if and only if the least hitting set for this family has more than $r$ elements. If some $w$ has empty support, equivalently if $n-1$ or $n-2$ is prime, then no odd $k$ defeats $n$. 
For even $k=2m$, the square-free summand must additionally be odd, so the relevant family is \[ \{w\in W(n):w\text{ odd}\}, \] and the same criterion is applied with $r-1$ in place of $r$. 

The script \texttt{Threshold.py} applies this criterion to every $108\leq n\leq10^4$, restricting to $2<p<n$ for Lemma~\ref{lem:computations}, and finds no exceptions. As a check, it reproduces the threshold $36$ for $\omega(k)\leq2$ from \cite{lee2025sum}, with $33$ attaining it, and also gives the thresholds quoted in the remark following Theorem~\ref{thm:main}. These thresholds are unchanged upon excluding $p=2$.

\subsection{Implementation} 

Reaching $2\cdot10^{12}$ required porting the reference \texttt{Python} scripts to \texttt{C++} with shared-memory parallelism, together with two arithmetic optimisations: chunk primes are produced by a segmented sieve of Eratosthenes rather than by repeatedly advancing to the next prime, a step whose runtime dominates the search near $10^{12}$, and the fallback searches pre-compute the primes up to $10^7$. Primality is decided deterministically by the twelve-base Miller--Rabin test of Sorenson and Webster \cite{sorenson2017strong}: an odd $n$ is prime if and only if it is a strong probable prime to each of $2,3,5,7,11,13,17,19,23,29,31,37$, provided
\[
   n<\psi_{12}=318\,665\,857\,834\,031\,151\,167\,461\approx3.19\cdot10^{23},
\]
$\psi_{12}$ being the least strong pseudoprime to those twelve bases. Our range ends at $2\cdot10^{12}$, eleven orders of magnitude below, so the test is unconditional throughout. A variant of the scripts replaces this by a Baillie--PSW test with Montgomery multiplication (faster, but exhaustive only conjecturally), with the primality test abstracted to a shared header; the constants and ranges reported here were obtained with the unconditional Sorenson--Webster test.

\subsection{Reproducibility} The script \texttt{verify\_results.py} checks that the recorded chunks cover the range exactly, with no gap or overlap, and independently re-derives witnesses and splits for sampled $n$ from the finite run, without importing the \texttt{C++}.

\section*{Acknowledgements}
Generative AI tools were used to assist with proofreading and presentation, and to help check and refine the algebraic and numerical estimates and the accompanying code. The authors take full responsibility for the mathematical content and conclusions. 
In addition, the authors thank Andy Booker for suggestions on the primality testing underlying Section~\ref{sec:computations} and
APC thanks the Heilbronn Institute for Mathematical Research for its support.

\bibliographystyle{amsplain} 
\bibliography{references}

\end{document}